\documentclass[10pt,a4paper]{article}
\usepackage[T1]{fontenc}
\usepackage{lmodern}
\usepackage[hmargin=28mm,vmargin=23mm]{geometry}
\usepackage{amsmath,amssymb,amsthm,microtype,fancyvrb}
\usepackage[hidelinks]{hyperref}
\hypersetup{pdftitle={A discrete wavefront construction for the no-three-in-line problem},
 pdfauthor={Thomas Prellberg}}
\newtheorem{theorem}{Theorem}

\newtheorem{lemma}[theorem]{Lemma}
\newcommand{\E}{\mathbb E}
\newcommand{\Prob}{\mathbb P}
\newcommand{\ind}{\mathbf 1}
\newcommand{\R}{\mathbb R}

\title{A discrete wavefront construction\\ for the no-three-in-line problem}
\author{Thomas Prellberg\\[3pt]
\small School of Mathematical Sciences, Queen Mary University of London\\
\small Mile End Road, London E1 4NS, United Kingdom\\
\small\texttt{t.prellberg@qmul.ac.uk}}
\date{7 December 2026}
\begin{document}
\setlength{\abovedisplayskip}{7pt plus 2pt minus 3pt}
\setlength{\belowdisplayskip}{7pt plus 2pt minus 3pt}
\setlength{\abovedisplayshortskip}{2pt plus 2pt}
\setlength{\belowdisplayshortskip}{4pt plus 2pt minus 2pt}
\maketitle
\begin{abstract}
I give a computer-assisted proof that the $n\times n$ integer grid
contains $(1.5050371-o(1))n$ points with no three collinear. A sweep
with at most one trial per site reduces the problem to two inequalities.
I verify them for a suitably scaled $6\times6$ array of integers.
\end{abstract}

\section{Introduction}

Let $D(n)$ be the greatest number of points in $\{0,\ldots,n-1\}^2$
with no three collinear. In 1975 Hall, Jackson, Sudbery and
Wild~\cite{hall} proved that $D(n)\ge(3/2-o(1))n$. I shall prove the following result.
\begin{theorem}\label{main}
$\displaystyle \liminf_{n\to\infty}\frac{D(n)}n
 \ge 1.5050371.$
\end{theorem}

Represent the site $(i,j)$ by $p=((i+1/2)/n,(j+1/2)/n)$ in the unit
square. Visit the sites in decreasing order of squared distance
$(1-x)^2+(1-y)^2$ from $c=(1,1)$, where $p=(x,y)$, settling ties
arbitrarily. This is the quadratic wavefront of~\cite{quad}.

The array in Section~\ref{geometry} assigns an integer $b$ to each of
$36$ equal squares. We aim to select each site there with
probability $b/(10n)$. The entries sum to $541$, so the unscaled
target is $541n/360+O(1)$ points. We obtain Theorem~\ref{main} by multiplying
these probabilities by a common factor. Theorem~\ref{sweep} gives two conditions under which the
loss in expectation is $o(n)$ for an arbitrary order of the sites.
Only in verifying them do we use the quadratic wavefront.

Related bounds have been claimed. For square-root and quadratic
wavefronts radon\_spectrist~\cite{sqrt,quad} reports $1.50501$ and
$1.53002475$, respectively. The warped wavefront of~\cite{warp} gives
$1.54509$ subject to the analytic reduction of~\cite{ag}. My object
is a short, self-contained proof of a strict improvement on $3/2$.

The integral of squared masses on the earlier parts of lines occurs
in~\cite{sqrt,quad}, with a related formulation in~\cite{ag}. I adapt
from~\cite{ag} the compensation on short lines, the mixed moments for
trials common to two sites and the use of weights saved at retirement.
With one turn per site a single product estimate (Lemma~\ref{product})
suffices both for common trials and for trials on a line.

\section{A criterion for an ordered sweep}\label{transfer}

Give each site $i$ a mass $m_i\ge0$, the probability with which we
wish to select it. Omit sites of zero mass and arrange the remainder
in any order. The masses and the order may depend on $n$ and are
fixed before the trials begin. Write $i<v$ if $i$ precedes $v$.
For a line $L$ through two grid sites and a site $v$ in the list put
\begin{equation}\label{loads}
 A_L=\sum_{i\in L}m_i,\qquad
 R_v=\sum_{\substack{j<i<v\\j,i,v\ \mathrm{collinear}}}m_jm_i .
\end{equation}
Under independent selection with probabilities $m_i$, these would
be the expected numbers of selected sites on $L$ and of selected
pairs preventing the selection of $v$, respectively.

\begin{theorem}\label{sweep}
Suppose $\max_i m_i=O(1/n)$ and that for some fixed $0<\varepsilon<1/4$
and all sufficiently large $n$,
\begin{equation}\label{conditions}
 A_L\le 2-\varepsilon\quad\text{for every line }L,\qquad
 R_v\le (1-2\varepsilon)\log n\quad\text{for every site }v .
\end{equation}
Then the sweep below selects a set with no three collinear and
expected size $\sum_i m_i-o(n)$.
\end{theorem}

The logarithm arises as follows. Once a line through $v$ contains
one selected site, a further success excludes $v$. To compensate for
a trial of probability $p$ on this line we multiply the weight of $v$
on failure by $(1-p)^{-1}$. Its logarithm increases by $p+O(p^2)$
for small $p$. We are thus led to count pairs consisting of a first
selection and a subsequent trial. We retire $v$ at weight
$n^{1-\varepsilon}$, leaving a margin $\varepsilon\log n$ over
the bound for $R_v$.

Write $L_{iv}$ for the line through $i$ and $v$, and $h_{iv}=h(L_{iv})$,
where the height $h(L)$ is the larger of the absolute coordinates
of a primitive integer vector parallel to $L$. There are at most
$1+n/h(L)$ grid sites on $L$, so $A_L=O(1/h(L))$ uniformly. We can
therefore fix an integer $H\ge1$ such that $A_L\le1-\varepsilon$
whenever $h(L)>H$. Call $L$ short if $h(L)\le H$ and long otherwise.
On a short line the mass may exceed one, and we compensate from the outset.

Initially all sites in the list are active and have weight one.
At the turn of an active site $i$ select it with probability
$p_i=m_iW_i$, where $W_i$ is its present weight. Let $X_i$ be the
indicator of selection. Use independent uniform random variables on
$[0,1]$, one per turn, and let $\mathcal F_i$ be the information
available through turn $i$. For each active $v>i$ put
\begin{equation}\label{update}
 W_v\ \longleftarrow\ W_v\frac{1-a_{vi}X_i}{1-a_{vi}p_i},\qquad
 a_{vi}=\begin{cases}
 1&\text{one point already selected on }L_{iv},\\
 1/2&\text{none selected on }L_{iv}\text{ and the line is short},\\
 0&\text{otherwise}.
 \end{cases}
\end{equation}
Use the occupations just before the trial. A second success on any
line reduces all remaining active weights there to zero, ensuring
legality. After all updates permanently remove sites of weight zero
and retire those of weight at least $n^{1-\varepsilon}$. Then apply
the cancellation tests below. At skipped turns, including those after
cancellation, put $p_i=X_i=0$ and make no updates.

Let $Z_v$ be the weight of $v$ at removal, retirement or cancellation,
or just before its own trial, whichever comes first. Until then each
multiplier in~\eqref{update} has conditional mean one and is at most
$(1-p_i)^{-1}$. Since $p_i\le n^{1-\varepsilon}\max_j m_j
=O(n^{-\varepsilon})$, we have, for all sufficiently large $n$,
\begin{equation}\label{frozen}
 \E Z_v=1,\qquad 0\le Z_v\le 2n^{1-\varepsilon}.
\end{equation}
The upper bound allows for the last update. Since $p_v=m_vZ_v$ when
$v$ is tried, only retirement and cancellation cost us mass.

Let $F_L$ be the product, initially one, of the multipliers
in~\eqref{update} due to trials on $L$, computed from its occupation
up to the second success even if no later site there is active.
Division by its value $F_L(i)$ before trial $i\in L$ removes from
$p_i$ the effect of earlier trials on $L$.

Cancel the remaining trials if either of the following running
bounds fails for any $L$ or any $v\ne w$.
\begin{align}
 S_L&=\sum_{\substack{i\in L\\ i\text{ tried}}}
                  \frac{p_i}{F_L(i)}\le A_L+\frac1{\log n},
                  \label{line}\\
 Q_{vw}&=\sum_{\substack{i\notin L_{vw},\ i<\min(v,w)\\
 i\text{ tried},\ v,w\text{ active at }i}} p_i
 \ind_{\{a_{vi}a_{wi}>0\}}
                  \le n^{-\varepsilon/2}.\label{pair}
\end{align}
Both sums use pre-trial data and include the trial causing cancellation
when it qualifies. In~\eqref{pair} we test order and activity before
evaluating the coefficients. Write $G$ for the event of cancellation.

On a short line with $N<2$ selections so far,
\[
 F_L=\frac{2-N}{2-S_L}.
\]
Indeed $a=1/(2-N)$ in~\eqref{update}. Replacing $N$ by $N+X_i$
and $S_L$ by $S_L+p_i/F_L(i)$ multiplies the quotient by precisely
the factor in~\eqref{update}. On a long line $F_L=1$ through the first
success. After that, each failure decreases $1/F_L$ by $p_i/F_L(i)$,
so $1-S_L\le 1/F_L\le 1$ until the second success.

In particular $F_L\ge 1/2$ before saturation. Hence each increment of
$S_L$ is at most $2p_i=O(n^{-\varepsilon})$. Even including the last
step, $S_L\le A_L+1/\log n+O(n^{-\varepsilon})$. This leaves
$2-S_L\ge\varepsilon/2$ on short lines and
$1-S_L\ge\varepsilon/2$ on long ones, justifying the identities
inductively and giving $F_L=O(1)$ while in use. No further trial takes
place on a saturated line. Summing $p_i=F_L(i)(p_i/F_L(i))$ and
allowing also for the last increment of $Q_{vw}$ gives
\begin{equation}\label{path}
 \sum_{i\in L}p_i\le C\left(\frac1{h(L)}+\frac1{\log n}\right),
 \qquad Q_{vw}\le 2n^{-\varepsilon/2}.
\end{equation}
Throughout the proof of Theorem~\ref{sweep} the estimates are uniform
in the sites, the order and the masses. Constants may depend on
$\varepsilon$, $H$ and the bound for $nm_i$. Further dependence is indicated by a subscript.

\section{Analysis of the sweep}

Two multipliers in~\eqref{update} may depend on the same trial.
To bound the expectation of a product we distinguish, for each pair
of sites, trials on their joining line from those counted in~\eqref{pair}.

\begin{lemma}\label{product}
Let $i$ range over a set of distinct sites. For each $i$ choose $M_i$ from
\[
 Z_i,\qquad p_i/m_i,\qquad X_i/m_i,\qquad
 p_i/(m_iF_L(i))\quad (L\ni i).
\]
Fix the sites and all choices, including the lines $L$, before the
sweep. The last three variables are zero if $i$ is skipped. We say
that the fourth omits $L$. Then, with $C$ independent of the number
of sites,
\[
 \E\prod_i M_i\le
 \exp\left(C\sum_{i<j}\big[n^{-\varepsilon/2}+(1/h_{ij}+1/\log n)
 \ind_{\{\text{neither variable omits }L_{ij}\}}\big]\right).
\]
\end{lemma}

\begin{proof}
Represent each $M_v$ by a factor initially equal to one, and let
$Y_t$ be their product after turn $t$. For $Z_v$ use the weight
itself, stopping at its frozen value. For the other
three variables set the factor to zero on removal, retirement or
cancellation before $v$'s turn, even if an omitted multiplier causes
removal. Otherwise use $W_v$, or $W_v/F_L$ if $L$ is omitted.
The test for activity precedes division, avoiding $0/0$ at saturation.
If $v$ is tried, retain the value just before the trial, except
that for the third variable we substitute $X_v/m_v$ at the trial.
Thereafter the factor is fixed.

At turn $i$ let $b_i$ count the later factors still varying for
which $a_{vi}\ne0$ and the multiplier is not omitted. Put $b_i=0$
at a skipped turn. Both $b_i$ and $p_i$ are $\mathcal F_{i-1}$-measurable.
For $b_i\le1$ the product of the multipliers has conditional mean
one. For $b_i\ge2$ it is at most
$(1-p_i)^{-b_i}\le\exp(4p_i\binom{b_i}{2})$, since $p_i\le1/2$
for large $n$. Setting further factors equal to zero only decreases
the product. If $X_i/m_i$ is substituted at the present trial, only
success contributes, and on success every later multiplier is at
most one. Moreover $\E[X_i/m_i\mid\mathcal F_{i-1}]=W_i$ when $i$
is tried. It follows that
\[
 Y_t\exp\left(-4\sum_{i\le t}p_i\binom{b_i}{2}\right)
\]
is a nonnegative supermartingale starting at one.
A pair $v,w$ occurs in $\binom{b_i}{2}$ only if the trial is counted
in $Q_{vw}$, or if $i\in L_{vw}$ and neither factor omits $L_{vw}$.
By~\eqref{path} the total subtracted in the exponent is at most the
exponent in the lemma. The final value of $Y_t$ is $\prod_i M_i$,
and the result follows on taking expectations.
\end{proof}

In each moment expansion we first fix a complete tuple of indices.
For products of $p_i$'s and $X_i$'s retain the first factor at each
site in a fixed order, bounding subsequent $p_i$'s
by $\beta=n^{1-\varepsilon}\max_i m_i=O(n^{-\varepsilon})$ and
subsequent $X_i$'s by one. Apply Lemma~\ref{product} once to the
whole tuple after these reductions. Each retained $p_i$ or $X_i$ contributes
$m_i$. We sum the resulting deterministic weights successively,
fixing the preceding indices without conditioning on trial outcomes.
For at most $3k$ factors, $k$ fixed,
the exponential is $O_k(1)$ even with $Z_v$ at a further site.
If all joining heights, including those to $v$, exceed $D\ge1$, it is
$1+O_k(D^{-1}+1/\log n+n^{-\varepsilon/2})$.

\begin{lemma}\label{global}
For every fixed $A>0$ we have $\Prob(G)=O_A(n^{-A})$.
\end{lemma}

\begin{proof}
In expanding $S_L^k$ take $k=\lceil(\log n)^3\rceil$, so that
$k/\log n$ dominates $\log n$. At each step new indices contribute
at most $A_L$ in all, and the at most $k$ old ones at most $2\beta$
each, since $F_L(i)\ge1/2$. All distinct factors omit $L$, so
\[
 \E S_L^k\le \exp(Ck^2n^{-\varepsilon/2})(A_L+2k\beta)^k .
\]
Here $k^2n^{-\varepsilon/2}=o(1)$ and $k\beta=o(1/\log n)$. Since
$A_L\le2$, the ratio of $A_L+2k\beta$ to $A_L+1/\log n$ is at most
$1-1/(4\log n)$ for large $n$, uniformly in $L$. Markov's inequality
therefore gives a probability $O(\exp(-(\log n)^2/4))$ of failure
on this line.

For $Q_{vw}$ take $k$ fixed. A trial $i\notin L_{vw}$ can affect
$u\in\{v,w\}$ on a long line only with a witness, an earlier
selection on $L_{ui}$. Hence
\[
 Q_{vw}\le\sum_{i\notin L_{vw}}p_i B_{vi}B_{wi},\qquad
 B_{ui}=\begin{cases}
 1 & L_{ui}\text{ short},\\
 \displaystyle\sum_{x<i,\ x\in L_{ui}\setminus\{v,w\}}X_x
 & L_{ui}\text{ long}.
 \end{cases}
\]
Expand the $k$th power, taking each trial index followed by its
witnesses. We bound the sum for one such group uniformly in the
preceding choices.

An index is old if used in a preceding group, even solely as a witness.
Old trial indices contribute $O_k(\beta)$ in all. There are $O_k(1)$
of them, and on either line there are $O_k(1)$ old witnesses and
total mass at most two for new ones.

To sum over new trial indices, assign height $d_{ui}=1$ to each
short line through $u$ and each line from $u$ to an old site.
Otherwise put $d_{ui}=h_{ui}$. The witness choices on $L_{ui}$
contribute $O_k(1/d_{ui})$, since in the latter case all witnesses
are new and have total mass $O(1/h_{ui})$. The witness sets are
disjoint since the lines meet only at $i$.

Only $O_k(1)$ lines change height. There are still $O_k(d)$ lines of height $d$ through either site,
each containing $O(n/d)$ grid sites. On any $t$ sites $i$ of a line
missing $w$ we have $\sum_i1/d_{wi}=O_k(\sqrt t)$, by counting the
distinct lines through $w$ up to height $\sqrt t$ and bounding each
remaining term by $1/\sqrt t$. By symmetry take $d_{vi}=d\le d_{wi}$.
On each such line through $v$ the sum of $1/d_{wi}$ is therefore
$O_k(\sqrt{n/d})$ and also $O(n/d^2)$. Splitting at $d=n^{1/3}$ gives
\[
 \sum_{i\notin L_{vw}}\frac1{d_{vi}d_{wi}}
 \le C_k\sum_{d\le n}\min\{\sqrt{n/d},n/d^2\}=O_k(n^{2/3}).
\]
For the original heights a stronger bound $n^{o(1)}$ is given in
Lemma~3.4A of both~\cite{sqrt,quad}. Multiplication by $m_i=O(1/n)$ gives
$O_k(n^{-1/3})$ for the new trial indices. Including the old indices
and repeating the estimate for each group gives
\[
 \E Q_{vw}^k\le C_k(\beta+n^{-1/3})^k=O_k(n^{-k\varepsilon}).
\]
Thus $\Prob(Q_{vw}>n^{-\varepsilon/2})=O_k(n^{-k\varepsilon/2})$
by Markov's inequality. Take $k>2(A+4)/\varepsilon$ and sum
the probabilities over the $O(n^4)$ pairs and lines.
\end{proof}

\begin{proof}[Proof of Theorem~\ref{sweep}]
It remains to estimate the weight lost by retirement. Put
\[
 I_v=\sum_{\substack{j<i<v\\j,i,v\ \mathrm{collinear}}} X_jp_i .
\]
Each update of $W_v$ belongs to just one line through $v$. Thus
$W_v=\prod_{L\ni v}F_L$ up to and including the update at which $v$
retires. The $O(H^2)$ short lines contribute $O(1)$ to $\log Z_v$
at retirement, since their factors are bounded above and away from zero.
On a long line an increase in $\log W_v$ requires a previous
selection $j$ on the line. The increase at trial $i$ is then at
most $-\log(1-p_i)=p_i+O(\beta p_i)$. Hence
$\log Z_v\le O(1)+(1+O(\beta))I_v$ on retirement, and
\begin{equation}\label{log}
 Z_v\ge n^{1-\varepsilon}\quad\Longrightarrow\quad I_v\ge(1-\varepsilon-o(1))\log n .
\end{equation}

By~\eqref{frozen}, $Z_v\,d\Prob$ is a probability measure.
In this measure the probability of retirement equals the expected
weight lost by retirement at $v$. For each fixed integer $k\ge1$
we shall prove, uniformly in $v$,
\begin{equation}\label{weighted}
 \E[Z_v I_v^k]\le \big((1-2\varepsilon)\log n\big)^k+o((\log n)^k).
\end{equation}
Take $D=(\log n)^{1/4}$, so that $D\to\infty$ but $D^2=o(\log n)$.
In expanding $I_v^k$ apply Lemma~\ref{product} to each complete tuple
with the extra factor $Z_v$. Call a pair exceptional if an endpoint is old
or if a line joining an endpoint to the other, to $v$ or to an
earlier endpoint has height at most $D$. Here heights have their
original meaning.

Ordinary choices for the next pair contribute at most $R_v$.
Exceptional ones contribute $O_k(1+D^2)$. Indeed an old endpoint
confines its partner to a line through $v$, with bounded mass and
$O_k(1)$ old sites. If both are new, one lies on one of $O_k(D^2)$
lines through $v$ or an earlier endpoint, since the line of the pair
itself passes through $v$. Each such line has bounded mass and the
first endpoint again confines the other to a single line.

The terms with no exceptional pair thus contribute at most
$(1+o(1))R_v^k$. For the others the exponential in
Lemma~\ref{product} is $O_k(1)$. Specifying one exceptional position
and summing over the remaining choices gives at most
\[
 O_k\big((1+D^2)(R_v+1+D^2)^{k-1}\big)
 =O_k((\log n)^{k-1/2}).
\]
This proves~\eqref{weighted} by~\eqref{conditions}.
Applying Markov's inequality under $Z_v\,d\Prob$ with the threshold
in~\eqref{log} gives
\[
 \limsup_{n\to\infty}\sup_v\E[Z_v\ind_{\{Z_v\ge n^{1-\varepsilon}\}}]
 \le \left(\frac{1-2\varepsilon}{1-\varepsilon}\right)^k .
\]
Now let $k\to\infty$. The bound tends to zero and no uniformity in $k$ is required.

Finally $\E X_v=\E p_v$, and $p_v=m_vZ_v$ unless $v$ is skipped.
A skipped site has $Z_v=0$ unless it retired or the sweep was
cancelled. Thus by~\eqref{frozen} and Lemma~\ref{global},
\[
 0\le m_v-\E X_v\le m_v\big(\E[Z_v\ind_{\{Z_v\ge n^{1-\varepsilon}\}}]
                   +2n^{1-\varepsilon}\Prob(G)\big)=o(m_v)
\]
uniformly. Summing and using $\sum_v m_v=O(n)$ proves the theorem.
\end{proof}

\section{The six-by-six pattern}\label{geometry}

Return to the order of sites in Section~1. Partition $[0,1)^2$ into
half-open squares of side $1/6$ and put
$\rho(x,y)=b_{\lfloor6x\rfloor,\lfloor6y\rfloor}/10$, with indices
starting at zero, where
\begin{equation}\label{table}
 (b_{ij})=
 \begin{pmatrix}
  0&27&28&23&22&19\\
 27&31&14&12&12&21\\
 28&14& 5& 8&10&15\\
 23&12& 8& 7& 8&12\\
 22&12&10& 8& 7&10\\
 19&21&15&12&10& 9
 \end{pmatrix}.
\end{equation}
Put $\rho=0$ elsewhere. I obtained the array by maximising the mass
subject to sampled line and angular inequalities, followed by integer
rounding with linear cuts. The proof uses only the displayed integers.

Give the site at $p$ mass $\rho(p)/n$. Each of the $36$ squares
contains $n^2/36+O(n)$ sites, so the total mass is $541n/360+O(1)$.
We verify the two inequalities of Theorem~\ref{sweep} in turn.

On a grid line through $p$ with primitive direction $e$, consecutive
sites are separated by $e/n$ in the unit square. Thus
\[
 A_L=\int_{\R}\rho(p+te)\,dt+O(1/n)
\]
uniformly, by summing with mesh $1/n$ on boundedly many constant
pieces. If $h=\|e\|_\infty$, the interval in $t$ inside the square has
length at most $1/h$. Hence the integral is at most $3.1/h$.
For $h=1$ the maxima in the axial directions and the directions
$(1,1)$ and $(1,-1)$ are respectively $119/60$, $67/60$ and $87/60$.
Indeed, the largest row sum is $119$ and the largest sums along the
two families of diagonals are $67$ and $87$. Between successive
intercepts through cell vertices the diagonal integral is affine.
In particular $A_L<1.99$ for large $n$, and $H=3$ suffices for the
selection rule.

To estimate $R_v$ we need only the part of each line already swept
out. For $p\in[0,1]^2$ and $\|e\|_\infty=1$ put
\[
 f_p(e)=\int_{\R}\rho(p+te)\ind_{\{|p+te-c|\ge |p-c|\}}\,dt .
\]
Thus length is measured by projection on the axis along which the
coordinate changes more rapidly. Writing the unoriented directions
as $(1,u)$ or $(u,1)$, put
\[
 J(p)=\int_{-1}^1\big(f_p((1,u))^2+f_p((u,1))^2\big)\,du .
\]
I shall show that, uniformly for the site $v$ at $p$ and for all
orders of sites at equal distances from $c$,
\begin{equation}\label{angular}
 R_v\le\frac{3}{\pi^2}J(p)\log n+O(1).
\end{equation}
For a primitive vector $e$ of height $h$, the mass preceding $v$
on the line in direction $e$ is
$h^{-1}f_p(e/h)+O(1/n)$. Indeed, the circle adds at most two cuts
to the intervals of summation and at most two sites on the line
can tie. The contribution to $R_v$ is at most half the square of
this mass, since each pair occurs twice in the square. There are
$O(h)$ directions of height $h$. Thus the leading terms sum to
$O(1/h)$ at height $h$, which accounts for the
logarithm, while the errors sum to
\[
 O\left(\sum_{h\le n}h\left(\frac1{hn}+\frac1{n^2}\right)\right)=O(1).
\]

To find the coefficient of $\log n$, write the primitive vectors
as $(h,b)$ or $(b,h)$. For either of the two squared functions $g$
in the integral for $J(p)$ we have
\[
 \sum_{h\le n}\frac1{h^2}
 \sum_{\substack{|b|\le h\\\gcd(b,h)=1}}g(b/h)
 =\frac{\log n}{\zeta(2)}\int_{-1}^1g(u)\,du+O(1).
\]
For fixed $t\in[-1,1]$ the integrand in $f_p$ is a step function
of $u$. It has uniformly bounded variation, since the moving point
crosses only a bounded number of cell edges and meets the circle
at most twice for $t\ne0$. For $t=0$ the integrand is constant. The
integrand vanishes for $|t|>1$. Integrating the variation in $t$
therefore bounds the variation of $f_p$, and hence of $g$, independently
of $p$. On an interval of length $1/j$ the error of the left endpoint
rule is at most $1/j$ times the variation there. Including the
endpoint $1$ gives $\sum_{|a|\le j}g(a/j)=j\int_{-1}^1g+O(1)$.
Inserting $\sum_{\ell\mid\gcd(b,h)}\mu(\ell)$ for the indicator
of coprimality and putting $h=\ell j$, $b=\ell a$, we obtain
\[
 \sum_{\ell\le n}\frac{\mu(\ell)}{\ell^2}
 \sum_{j\le n/\ell}\left(\frac1j\int_{-1}^1g(u)\,du+O(j^{-2})\right).
\]
The inner harmonic sum is $\log n-\log\ell+O(1)$ uniformly for
$1\le\ell\le n$. The assertion follows from
$\sum_{\ell\ge1}\mu(\ell)/\ell^2=1/\zeta(2)$ and
$\sum_{\ell\ge1}(1+\log\ell)/\ell^2<\infty$.
Only the diagonals are counted twice, at a cost $O(1)$. The factor
$1/2$ for the pairs gives $1/(2\zeta(2))=3/\pi^2$ in~\eqref{angular}.

It remains to bound $J(p)$ strictly below $\pi^2/3$. The following
rational bound is convenient for the subsequent change of scale.

\begin{lemma}\label{finite}
For every $p\in[0,1]^2$ we have
\[
 J(p)\le J_*:=\frac{12678736196647}{3865470566400}<3.28 .
\]
\end{lemma}

\section{The finite calculation}

\begin{proof}[Proof of Lemma~\ref{finite}]
Dilate the square to side $M=6Q$, $Q=32768$, and use the entries
of~\eqref{table} as heights, multiplying $f_p(e)$ by $10M$.
Interchange coordinates for $(u,1)$ by symmetry. Reflecting each
ray from $p$ together with the density and $c$, we may take its
direction to be $(1,m)$, $0<m<1$. Opposite rays use complementary
reflections. Cell edges have length zero along such rays, and the
endpoints of the $N$ equal slope intervals have measure zero.

Consider a reflected point $(x,y)$ in a closed box
$[X,X+d]\times[Y,Y+d]$ lying within the closure of one cell,
and fix a slope interval $a/N<m<b/N$, where $b=a+1$. Write $(c_x,c_y)$ for the
reflected corner, with both coordinates in $\{0,M\}$. The initial point
lies on the circle and has measure zero. Expanding the squared distance
shows that the contributing part of the ray begins, apart from this point,
at abscissa
\[
 x+\frac{2[(c_x-x)+m(c_y-y)]_+}{1+m^2},\qquad [z]_+=\max(z,0).
\]
A lower bound is obtained by taking $X$ outside the positive part,
$X+d,Y+d$ inside, and $b/N$ in the denominator. In the numerator
use $a/N$ if $c_y=M$ and $b/N$ otherwise. Rounding down gives \texttt{start} in the program.

For the integration use the signed jumps of the density as
in~\cite{warp}. In each vertical strip let $[L,R]$ be the nonempty
part, if any, to the right of \texttt{start}. Begin with the height
in row $\lfloor Y/Q\rfloor$, extending this row downwards if necessary.
Add the successive jumps, including the fall to zero at the top of
the square. The resulting function is nonnegative and agrees almost
everywhere with the density along the ray from $(x,y)$. Extending
the integral back to \texttt{start} can therefore only increase it.

\newpage
For each subsequent horizontal edge $jQ$ the crossing abscissa $q$
satisfies
\[
 X+\frac{N(jQ-Y-d)}b\ \le\
 q=x+\frac{jQ-y}{m}\ \le\
 X+d+\frac{N(jQ-Y)}a ,
\]
where the last bound is infinite if $a=0$. Here $jQ-Y-d\ge0$
because the box lies in one cell. A jump contributes its signed size times the remaining width
$R-\min(R,\max(L,q))$, which decreases as $q$ increases.
For a positive jump use the lower bound rounded down. For a negative
jump use the upper bound rounded up. When
$a=0$ the board edge $M$ bounds the clipped crossing
$\min(R,\max(L,q))$, even if $q>M$.

The projection of the chord has length at most $M$, so we may
replace the sum of the two ray bounds by its minimum with $31M$.
Let $V$ be the sum of the squares of the resulting bounds over
the $N$ intervals for each choice of axis and sign. Each interval
has length $1/N$. On restoring the original scale we obtain,
throughout the box,
\[
 J(p)\le V/(100M^2N).
\]
Start with the $6\times6$ cells and bisect both coordinates whenever
the bound exceeds $3.28$, doubling $N$ at each subdivision.
Transposition permits omission of the boxes with $X>Y$ in the
original coordinates. At depth $k$ the code uses $N=16\cdot2^k$. All box corners have integer coordinates through depth eleven.

The program in Appendix~\ref{code} tests $60\,572$ boxes, none deeper than eight. Its largest
accepted upper bound, rounded upwards to a multiple of $1/(100M^2)$,
is $J_*$.
All calculations fit in signed 64-bit arithmetic. In particular
$N\le32768$, the projection numerator is at most $4N^2M$ in absolute
value, the absolute sum of the jump contributions per ray is at most
$7\cdot31M$, and $V\le 4\cdot32768(31M)^2<2^{63}$.
\end{proof}

\begin{proof}[Proof of Theorem~\ref{main}]
Replace $\rho$ by $s\rho$, where $1\le s<\pi/\sqrt{3J_*}$ is fixed.
This multiplies $A_L$ by $s$ and $R_v$ by $s^2$. Since $s<1.002$
by $\pi<22/7$, we have $s(119/60)<1.99$ and $3.1s/4<0.8$.
Choose $0<\varepsilon<0.01$ with $3s^2J_*/\pi^2<1-2\varepsilon$.
By~\eqref{angular} and Lemma~\ref{finite} both bounds
in~\eqref{conditions} hold for large $n$, with $H=3$ in the sweep.
Some outcome therefore has at least $541sn/360-o(n)$ points.
Taking the supremum over fixed $s$
gives, using $\pi>3.14159265$,
\[
 \liminf_{n\to\infty}\frac{D(n)}n
 \ge\frac{541\pi}{360\sqrt{3J_*}}>1.5050371.\qedhere
\]
\end{proof}

\paragraph{Acknowledgement.}
I used OpenAI's ChatGPT and Codex extensively in developing the
argument, searching for the array, writing and testing the verification
program, and drafting and checking the text.

\clearpage
\appendix
\section{Complete verification program}\label{code}
Save the listing as \texttt{six.cpp}, compile with
\texttt{c++ -std=c++17 -O3 six.cpp -o six} and run \texttt{./six}.
The program takes no input. It exits with status one if a box remains
unresolved. The first output line counts the boxes at each depth.
\begin{Verbatim}[fontsize=\normalsize]
#include <algorithm>
#include <cstdio>
#include <cstdlib>
using namespace std;
using I=long long;
constexpr I Q=32768, M=6*Q;
constexpr I h[6][6]={
 {0,27,28,23,22,19}, {27,31,14,12,12,21}, {28,14,5,8,10,15},
 {23,12,8,7,8,12}, {22,12,10,8,7,10}, {19,21,15,12,10,9}};

I ray(I X,I Y,I d,I a,I N,int r,int s){
  if(r) X=M-X-d;
  if(s) Y=M-Y-d;
  I b=a+1, cx=r?0:M, cy=s?0:M;
  I w=N*(cx-X-d)+(s?b:a)*(cy-Y-d);
  I start=X+2*N*max(0LL,w)/(N*N+b*b), sum=0;
  for(I i=start/Q;i<6;i++){
    I L=max(start,i*Q),R=(i+1)*Q,old=0;
    for(I j=Y/Q;j<=6;j++){
      I v=j==6?0:h[r?5-i:i][s?5-j:j], c=v-old; old=v;
      I cut=j==Y/Q?L:c>0?X+N*(j*Q-Y-d)/b:
                         a?X+d+(N*(j*Q-Y)+a-1)/a:M;
      sum+=c*(R-clamp(cut,L,R));
    }
  }
  return sum;
}
I boxes[12],peak=0;
void test(I x,I y,I d,int k){
  if(x>y)return;
  boxes[k]++;
  I N=16LL<<k,v=0;
  for(int t=0;t<2;t++)for(int s=0;s<2;s++)for(I a=0;a<N;a++){
    I X=t?y:x,Y=t?x:y;
    I z=min(31*M,ray(X,Y,d,a,N,0,s)+ray(X,Y,d,a,N,1,1-s));
    v+=z*z;
  }
  if(v<=328*M*M*N){peak=max(peak,(v+N-1)/N);return;}
  if(k==11)exit(1);
  for(int j=0;j<4;j++)test(x+d/2*(j%2),y+d/2*(j/2),d/2,k+1);
}
int main(){
  for(int i=0;i<6;i++)for(int j=i;j<6;j++)test(i*Q,j*Q,Q,0);
  for(I v:boxes)printf("%lld ",v);
  printf("\nPASS %lld / %lld\n",peak,100*M*M);
}
\end{Verbatim}
\noindent The output is
\begin{Verbatim}[fontsize=\normalsize]
21 75 266 922 3261 10738 23803 21317 169 0 0 0
PASS 12678736196647 / 3865470566400
\end{Verbatim}
\end{document}